\documentclass[11pt,a4paper]{article}

\usepackage[utf8]{inputenc}
\usepackage[T1]{fontenc}
\usepackage{amsmath,amssymb,amsthm}
\usepackage{geometry}
\usepackage[colorlinks=true,linkcolor=blue,citecolor=blue,urlcolor=blue]{hyperref}

\theoremstyle{plain}
\newtheorem{theorem}{Theorem}[section]
\newtheorem{lemma}[theorem]{Lemma}
\newtheorem{corollary}[theorem]{Corollary}
\newtheorem{proposition}[theorem]{Proposition}
\theoremstyle{definition}
\newtheorem{definition}[theorem]{Definition}

\numberwithin{equation}{section}
\allowdisplaybreaks

\newcommand{\qp}[2]{(#1;q)_{#2}}
\newcommand{\cq}{c_q}

\title{\textbf{An Extended Heine Function}}

\author{\textbf{S. Ahmad Ali}\\[4pt]
\normalsize Department of Mathematics \& Computer Science,\\
\normalsize Babu Banarasi Das University,  Lucknow 226 028, India\\
\normalsize Email: ali.bbdu@gmail.com}

\date{}

\begin{document}

\maketitle

\begin{abstract}
We define an extended Heine function by inserting a symmetric $q$-extended beta function, which depends on a nonnegative extension parameter, into the coefficients of Heine's basic hypergeometric series; for vanishing parameter Heine's series is recovered. For positive parameter the function converges in the unit disc, continues meromorphically to the plane with explicit poles and residues, and is a positive combination of $q$-binomial series. We prove an extension of Heine's first transformation, $q$-binomial limits, contiguous relations, a $q$-difference relation in the extension parameter, a $q$-difference equation in the argument, an Euler-type integral, a finite $q$-binomial formula and a summation formula of Chu--Vandermonde type. Euler's transformation is shown not to extend in general. An extended confluent Heine function is also introduced.
\end{abstract}



\bigskip

%.......................................................................................................Section 1

\section{Introduction}
The basic hypergeometric series introduced by Heine in 1846 and 1847 \cite{Heine,Heine2} is the oldest and most fundamental $q$-analogue of the Gauss hypergeometric series. It contains the base $q$ as an additional parameter, tends termwise to the Gauss series when $q$ tends to one, and has become the model for the whole theory of basic hypergeometric series; see Gasper and Rahman \cite{GR}, of Andrews, Askey and Roy \cite{AAR}, and of Fine \cite{Fine}. The classical summation and transformation formulas of the Gauss series, namely those of Gauss, Chu and Vandermonde, Euler and Pfaff, have $q$-analogues, several of which go back to Heine, and the series satisfies a $q$-difference equation of the second order in its argument \cite{GR}. Basic hypergeometric series also enter the evaluation of $q$-integrals and the theory of partitions \cite{Andrews, Fine}. It also frequently occurs in quantum groups, combinatorics and statistical mechanics \cite{Koelink, Andrews, Fine}. Further, the terminating Heine series include the little $q$-Jacobi polynomials, a starting point of the theory of $q$-orthogonal polynomials \cite{KLS,Ismail}.

Special functions, and in particular the gamma and beta functions, have been generalised in many directions. In the context of the present work we mention the generalisation in which an exponential factor is inserted into the integrals that define the gamma and beta functions. Chaudhry and Zubair introduced the extended incomplete gamma functions \cite{CZ1994,CZbook}, and Chaudhry, Qadir, Rafique and Zubair extended Euler's beta function by an exponential factor in the integrand \cite{CQRZ}. Replacing the beta function by this extension in the coefficients of the Gauss series, Chaudhry, Qadir, Srivastava and Paris obtained the extended Gauss and confluent hypergeometric functions \cite{CQSP}; further extensions with other kernels have been studied in \cite{OOA,PCP,LMA}.

The author has introduced a $q$-extended beta function in \cite{PaperA}, in which $q$ is the base, with a $q$-exponential kernel and an exactly symmetric weight. It is a specific symmetric deformation of the beta integral of Ramanujan and of Askey and Roy \cite{Ramanujan,AskeyRoy}, and not a unique or canonical $q$-analogue of the extended beta function. The natural next step, which this paper takes, is to insert it into the coefficients of Heine's series. The function so obtained is the extended Heine function. Here the word extended refers to the extension parameter and not to a $q$-extension, since Heine's function is already a $q$-extension of the Gauss function.

The main results are as follows. For positive extension parameter the extended Heine function is analytic in the unit disc, has a simple pole at one, and continues to a meromorphic function on the whole plane, whose poles and residues are explicit (Theorem~\ref{thm:merom}). The continuation shows that the function is a positive combination of $q$-binomial series. We obtain $q$-binomial limits, a $q$-derivative formula, contiguous relations in all three parameters, a $q$-difference relation in the extension parameter, a $q$-difference equation in the argument, an Euler-type integral representation and an extension of Heine's first transformation. For terminating series we prove a finite $q$-binomial formula and a summation formula of Chu--Vandermonde type, whereas Euler's transformation does not extend in general. Finally we define an extended confluent Heine function and extend several of these results to it. Compared with the classical extended Gauss function \cite{CQSP}, what is new is the meromorphic continuation with explicit residues, the expansion as a positive combination of $q$-binomial series, the $q$-difference equation in the argument, the moment form of the Chu--Vandermonde-type sum, an extension of Heine's first transformation, and the failure of Euler's transformation. A feature inherited from the classical normalisation is that, for positive extension parameter, the function takes a value smaller than one at the origin (see the discussion following Definition~\ref{def:Phi}).

%.......................................................................................................Section 2

\section{Preliminaries}
Throughout, the base $q$ lies strictly between zero and one. We use the constants
\[
L=\log\frac1q,\qquad \cq=\frac{1-q}{L},
\]
and, for real $s$, the $q$-shifted factorial,  $q$-number and the $q$-gamma function \cite{GR} are
\[
\qp{a}{s}=\frac{\qp{a}{\infty}}{\qp{aq^s}{\infty}},\qquad [s]=\frac{1-q^s}{1-q},\qquad \Gamma_q(x)=(1-q)^{1-x}\,\frac{\qp{q}{\infty}}{\qp{q^x}{\infty}}, x>0.
\]
$\Gamma_q(x)$ satisfies $\Gamma_q(x+1)=[x]\,\Gamma_q(x)$, and it tends to the gamma function $\Gamma(x)$ as $q$ tends to one from below. The $q$-exponential, defined for $w\ge0$, satisfies
\begin{equation}\label{eq:eshift}
e_q(-w)=\frac1{\qp{-(1-q)w}{\infty}},\qquad e_q(-qw)=\bigl(1+(1-q)w\bigr)\,e_q(-w).
\end{equation}
The $q$-binomial theorem states that, for $\lvert u\rvert<1$,
\begin{equation}\label{eq:qbin}
\sum_{n=0}^\infty\frac{(q^a;q)_n}{(q;q)_n}\,u^n=\frac{(q^au;q)_\infty}{(u;q)_\infty},
\end{equation}
and its terminating form, valid for every $u$ and every positive integer $N$, is
\begin{equation}\label{eq:qbinfin}
\sum_{n=0}^N\frac{(q^{-N};q)_n}{(q;q)_n}\,u^n=(q^{-N}u;q)_N .
\end{equation}
The Jackson difference operator is $D_{q,z}f(z)=(f(z)-f(qz))/((1-q)z)$, and likewise in the variable $p$.

We recall the definition and the properties of the $q$-extended beta function of \cite{PaperA} that are used here. For the weight and the kernel
\begin{equation}\label{eq:w}
w_{x,y}(t)=\frac{(-q^{y}t,\,-q^{x+1}/t;q)_\infty}{(-t,\,-q/t;q)_\infty},
\end{equation}
\begin{equation}\label{eq:K}
K_p(t)=e_q(-pt)\,e_q\!\Bigl(-\frac{pq}t\Bigr),
\end{equation}
and the $q$-extended beta function is
\begin{equation}\label{eq:Bq}
B_q(x,y;p)=\cq\int_0^\infty w_{x,y}(t)\,K_p(t)\,\frac{dt}t,
\end{equation}
for positive $x$, $y$ and nonnegative $p$, and for all real $x$, $y$ when $p$ is positive. The weight satisfies the recurrence relations
\begin{equation}\label{eq:wshift}
w_{x,y}(t)=\Bigl(1+\frac{q^{x+1}}t\Bigr)w_{x+1,y}(t),
\end{equation}
\begin{equation}\label{eq:wshift2}
w_{x+n,y}(t)=\frac{w_{x,y}(t)}{(-q^{x+1}/t;q)_n}.
\end{equation}
The moments of $w_{x,y}K_p$ are
\begin{equation}\label{eq:moment}
M_k(x,y;p)=\cq\int_0^\infty w_{x,y}(t)\,K_p(t)\,t^{k}\,\frac{dt}t ,
\end{equation}
for the same $x$, $y$ and $p$ as in \eqref{eq:Bq}; for $p=0$ the moment $M_k$ is defined only when $-x<k<y$. Thus $B_q=M_0$. (In \cite{PaperA} the moments are written $m_k(p)$ without the factor $\cq$, so that $M_k=\cq\,m_k$.)
The following properties are proved in \cite{PaperA}.
\begin{enumerate}
\item[(P1)] Symmetry and value at $p=0$: the function $B_q(x,y;p)$ is symmetric in $x$ and $y$, and for positive $x$, $y$
\[
B_q(x,y;0)=\frac{\Gamma_q(x)\Gamma_q(y)}{\Gamma_q(x+y)},\qquad 0<B_q(x,y;p)\le B_q(x,y;0).
\]
\item[(P2)] Expansion in $q^x$: for positive $p$ and real $y$ there are numbers $\kappa_k(y;p)>0$ with
\[
B_q(x,y;p)=\sum_{k\ge0}\kappa_k(y;p)\,q^{kx}\qquad\text{for all real }x,
\]
absolutely convergent. In particular $B_q(x,y;p)$ decreases to $\kappa_0(y;p)>0$ as $x\to\infty$, with difference $O(q^x)$, and by symmetry $B_q(x,y;p)\to\kappa_0(x;p)$ as $y\to\infty$. Explicitly, with $w_{\infty,y}(t)=\lim_{x\to\infty}w_{x,y}(t)$,
\[
\kappa_k(y;p)=\frac{q^{k(k+1)/2}}{(q;q)_k}\,\cq\int_0^\infty w_{\infty,y}(t)\,K_p(t)\,t^{-k}\,\frac{dt}t .
\]
For $p=0$ and $y>0$ the same expansion holds for $x>0$ with 
\[
\kappa_k(y;0)=\dfrac{(1-q)\qp q\infty\,\qp{q^y}{k}}{\qp{q^y}\infty\,\qp q k}, 
\]
in particular $\kappa_0(y;0)=(1-q)\qp q\infty/\qp{q^y}\infty$.
\item[(P3)] Contiguous relation:
\[
B_q(x,y;p)=B_q(x+1,y;p)+B_q(x,y+1;p)-(1-q^{x+y+1})\,B_q(x+1,y+1;p).
\]
\item[(P4)] $p$-difference relation: for positive $p$,
\begin{multline*}
D_{q,p}B_q(x,y;p)=-\Bigl[q^{1-y}\bigl(B_q(x,y-1;p)-B_q(x,y;p)\bigr)\\
+q^{1-x}\bigl(B_q(x-1,y;p)-B_q(x,y;p)\bigr)+(1-q)qp\,B_q(x,y;p)\Bigr].
\end{multline*}
\item[(P5)] Difference equation in $x$: for positive $p$ and real $y$ there are polynomials $C_0,\dots,C_3$ in $X=q^x$, with coefficients depending on $q$, $Y=q^y$ and $p$ and not all identically zero, such that
\[
\sum_{j=0}^3C_j(q^x)\,B_q(x+j,y;p)=0\qquad\text{for all real }x.
\]
\item[(P6)] Classical limit: $B_q(x,y;p)$ tends to $e^{2p}B(x,y;p)$ as $q$ tends to one from below, where $B(x,y;p)$ is the extended beta function of \cite{CQRZ}.
\item[(P7)] Moments at $p=0$: for $x>0$, $y>0$ and every integer $k$ with $-x<k<y$,
\[
M_{k}(x,y;0)=B_q(x,y;0)\,q^{-k(k-1)/2}\,(q^x;q)_k\,(q^y;q)_{-k}.
\]
\end{enumerate}
Finally we write
\[
\tilde B_q(x,y;p)=g(p)\,B_q(x,y;p),\qquad g(p)=e_q(-p)\,e_q(-qp) 
\]
By \eqref{eq:eshift}, $g(qp)=h(p)\,g(p)$ with $h(p)=(1+(1-q)p)(1+(1-q)qp)$. The factor $g(p)$ is the value of the kernel at $t=1$. Thus $g$ is the factor written $N(p)$ in \cite{PaperA} (not to be confused with the integer $N$ used below), and $\tilde B_q$ is the normalised function of \cite{PaperA}. In (P1)--(P7) the variables $x$, $y$ are free; from Section~3 on, $y=c-b$. It is chosen so that, by (P6), $\tilde B_q$ tends to $B$ as $q$ tends to one, and it satisfies $0<g(p)<1$ for positive $p$.

%.......................................................................................................Section 3

\section{The extended Heine function}
\begin{definition}[Extended Heine function]\label{def:Phi}
Let $a>0$, $b>0$, $c>b$, $p\ge0$ and $y=c-b$. We define extended Heine function as
\begin{equation}\label{eq:Phi}
{}_2\Phi_1(q^a,q^b;q^c;q,z;p)=\sum_{n=0}^\infty\frac{(q^a;q)_n}{(q;q)_n}\,\frac{\tilde B_q(b+n,y;p)}{B_0(b,c)}\,z^n ,
\end{equation}
where $B_0(b,c)=B_q(b,c-b;0)=\Gamma_q(b)\Gamma_q(c-b)/\Gamma_q(c)$.
\end{definition}
We abbreviate the left side of \eqref{eq:Phi} to $\Phi(a,b;c;z)$, or to $\Phi(z)$ when the parameters are fixed; the dependence on $p$ and $q$ is understood.

Since $\Gamma_q(s+1)=[s]\Gamma_q(s)$, the normalising constants satisfy
\begin{align}
\frac{B_0(b+1,c+1)}{B_0(b,c)}&=\frac{[b]}{[c]},&
\frac{B_0(b,c+1)}{B_0(b,c)}&=\frac{[c-b]}{[c]},&
\frac{B_0(b+1,c+2)}{B_0(b,c)}&=\frac{[b][c-b]}{[c][c+1]},\notag\\
\frac{B_0(b-1,c-1)}{B_0(b,c)}&=\frac{[c-1]}{[b-1]},&
\frac{B_0(b,c-1)}{B_0(b,c)}&=\frac{[c-1]}{[c-b-1]}.&&\label{eq:B0ratios}
\end{align}

For $p=0$ one has $\tilde B_q=B_q(\cdot;0)$, so by (P1) the coefficient of $z^n$ in \eqref{eq:Phi} is $\frac{(q^a;q)_n\,(q^b;q)_n}{(q;q)_n\,(q^c;q)_n}$, and $\Phi$ is exactly Heine's series ${}_2\phi_1(q^a,q^b;q^c;q,z)$.

For positive $p$ the constant term of $\Phi$ is 
\[
\Phi(0)=\tilde B_q(b,y;p)/B_0(b,c)=g(p)B_q(b,y;p)/B_q(b,y;0)<1,
\]
by (P1) and $g<1$; it equals one only for $p=0$. This is inherited from the classical normalisation by $B(b,c-b)$ in the extended Gauss function. Dividing by $\tilde B_q(b,y;p)$ instead would give a function with value one at the origin, but then the coefficients would no longer be those of Definition~\ref{def:Phi}, and the relations below would change.

\begin{lemma}[Convergence]\label{lem:conv}
For all admissible parameters, every coefficient of \eqref{eq:Phi} is positive and bounded by 
\[
M=e_q(-p)\,e_q(-qp) / (q;q)_\infty\,(q^c;q)_\infty.
\] 
Hence the series converges absolutely for $\lvert z\rvert<1$, uniformly in $p$.
\end{lemma}
\begin{proof}
By (P1),
\[
\tilde B_q(b+n,y;p)\le g(p)\,B_q(b+n,y;0)=\frac{\Gamma_q(b+n)\Gamma_q(y)}{\Gamma_q(c+n)} .
\]
Since $\Gamma_q(b+n)/\Gamma_q(b)=(q^b;q)_n/(1-q)^n$ and $\Gamma_q(c)/\Gamma_q(c+n)=(1-q)^n/(q^c;q)_n$, we get
\[
\frac{\tilde B_q(b+n,y;p)}{B_0(b,c)}\le g(p)\,\frac{(q^b;q)_n}{(q^c;q)_n}\le\frac{g(p)}{(q^c;q)_\infty}.
\]
Finally $0<(q^a;q)_n\le1$ and $(q;q)_n\ge(q;q)_\infty$. The convergence is uniform in $p$ because $g(p)\le1$.
\end{proof}

For positive $p$ we write $\kappa_k$ for $\kappa_k(y;p)$ as in (P2), and put
\[
A_n=\frac{(q^a;q)_n}{(q;q)_n}, \qquad A_\infty=\frac{(q^a;q)_\infty}{(q;q)_\infty},\qquad T_\infty=\frac{A_\infty\,g(p)\,\kappa_0(y;p)}{B_0(b,c)} .
\]
\begin{proposition}[Pole at one]\label{prop:pole}
Let $p$ be positive and let $\tau_n$ denote the coefficient of $z^n$ in \eqref{eq:Phi}. Then $\tau_n=T_\infty+O(q^n)$, and
\[
\Phi(z)=\frac{T_\infty}{1-z}+H(z),\qquad H(z)=\sum_{n\ge0}(\tau_n-T_\infty)\,z^n,
\]
where $H$ is analytic in the disc $\lvert z\rvert<1/q$. Hence $\Phi$ continues meromorphically to this disc, with a simple pole of residue $-T_\infty$ at one as its only singularity there.
\end{proposition}
\begin{proof}
By (P2), $d(x)=B_q(x,y;p)-\kappa_0(y;p)=\sum_{k\ge1}\kappa_k(y;p)\,q^{kx}\ge0$ for all real $x$, since all $\kappa_k$ are positive. Hence, for $n\ge0$,
\[
d(b+n)=\sum_{k\ge1}\kappa_k\,q^{kb}\,q^{kn}\le q^n\sum_{k\ge1}\kappa_k\,q^{kb}=q^n\,d(b).
\]
Moreover $A_n/A_\infty=(q^{n+1};q)_\infty/(q^{a+n};q)_\infty=1+O(q^n)$. Together these give $\tau_n=T_\infty+O(q^n)$, and the series for $H$ converges for $\lvert z\rvert<1/q$.
\end{proof}

\begin{theorem}[Meromorphic continuation and residues]\label{thm:merom}
Let $p$ be positive. For $\lvert z\rvert<1$,
\begin{equation}\label{eq:heinexp}
\Phi(z)=\frac{g(p)}{B_0(b,c)}\sum_{k\ge0}\kappa_k\,q^{kb}\,\frac{(q^{a+k}z;q)_\infty}{(q^kz;q)_\infty},
\end{equation}
and the right side defines a meromorphic function on the complex plane, whose poles are simple and lie among the points $q^{-m}$, $m=0,1,2,\dots$. The residue at $q^{-m}$ is
\begin{equation}\label{eq:residues}
\operatorname*{Res}_{z=q^{-m}}\Phi=\frac{g(p)}{B_0(b,c)}\sum_{k=0}^m\kappa_k\,q^{kb}\,\theta_{k,m},
\end{equation}
where
\[
\theta_{k,m}=\frac{-\,q^{-m}\,(q^{a+k-m};q)_\infty}{(-1)^{m-k}\,q^{-(m-k)(m-k+1)/2}\,(q;q)_{m-k}\,(q;q)_\infty}.
\]
\end{theorem}
\begin{proof}
By (P2),
\[
\tilde B_q(b+n,y;p)=g(p)\sum_{k\ge0}\kappa_k\,q^{kb}\,q^{kn},\qquad \sum_{k\ge0}\kappa_kq^{kb}=B_q(b,y;p)<\infty .
\]
Since $0<A_n\le1/(q;q)_\infty$, for $\lvert z\rvert<1$
\[
\sum_{n,k}A_n\,\kappa_kq^{kb}\,\lvert q^kz\rvert^n\le\frac{B_q(b,y;p)}{(q;q)_\infty\,(1-\lvert z\rvert)}<\infty,
\]
so the double series may be summed in either order. The sum over $n$ is \eqref{eq:qbin} with $u=q^kz$, which gives \eqref{eq:heinexp}.

Each summand is meromorphic on the plane, with simple poles at the zeros of $(q^kz;q)_\infty$, namely at $q^{-k-j}$ for $j\ge0$. Let $\Omega$ be a compact set. For all $k$ beyond some $k_0(\Omega)$ one has $q^k\lvert z\rvert\le\frac12$ on $\Omega$, and then
\[
\lvert(q^{a+k}z;q)_\infty\rvert\le(-\tfrac12;q)_\infty,\qquad \lvert(q^kz;q)_\infty\rvert\ge(\tfrac12;q)_\infty>0,
\]
so the summands are bounded on $\Omega$ uniformly in $k$. Since $\sum_k\kappa_kq^{kb}$ is finite, the series converges locally uniformly away from the points $q^{-m}$, after removing finitely many summands. Hence it is meromorphic, with simple poles among the points $q^{-m}$. Cancellation among the terms of \eqref{eq:residues} cannot be excluded in general, since the numbers $\theta_{k,m}$ change sign with $m-k$ and may vanish when $a+k-m$ is a nonpositive integer; only the pole at $z=1$ is guaranteed, with residue $-T_\infty\ne0$ (Proposition~\ref{prop:pole}). A second form of the continuation, with an entire numerator, is given in Theorem~\ref{thm:heine1}.

At $q^{-m}$ only the summands with $k\le m$ have a pole, through the factor $1-q^{m}z$ of $(q^kz;q)_\infty$. The remaining factors of the denominator contribute
\[
\prod_{i=-(m-k)}^{-1}(1-q^{i})\prod_{i\ge1}(1-q^i)=(q^{-(m-k)};q)_{m-k}\,(q;q)_\infty,
\]
where $(q^{-N};q)_N=(-1)^Nq^{-N(N+1)/2}(q;q)_N$, and the residue of $(1-q^mz)^{-1}$ is $-q^{-m}$. This gives \eqref{eq:residues}.
\end{proof}

Formula \eqref{eq:heinexp} shows that, for positive $p$, the extended Heine function is a positive combination of $q$-binomial series. The dependence on the extension parameter is carried by the coefficients $\kappa_k$ and by the factor $g(p)$, and it enters the residues explicitly. The next result gives two limits in which only one $q$-binomial series remains.

\begin{proposition}[$q$-binomial limits]\label{prop:qbin}
Let $p$ be positive, $a$ positive and $\lvert z\rvert<1$.
\begin{enumerate}
\item[(a)] For fixed $y>0$, as $b\to\infty$ with $c=b+y$,
\[
\Phi(a,b;b+y;z)\longrightarrow\rho(y;p)\,\frac{(q^az;q)_\infty}{(z;q)_\infty}
\]
where
\[
\rho(y;p)=g(p)\,\frac{\kappa_0(y;p)\,(q^y;q)_\infty}{(1-q)\,(q;q)_\infty}.
\]
\item[(b)] For fixed $b>0$, as $c\to\infty$,
\[
\Phi(a,b;c;z)\longrightarrow\frac{g(p)\,(q^b;q)_\infty}{(1-q)\,(q;q)_\infty}
\sum_{n\ge0}\frac{(q^a;q)_n}{(q;q)_n}\,\kappa_0(b+n;p)\,z^n .
\]
\end{enumerate}
Moreover $0<\rho(y;p)<1$; for $p=0$ the factor $\rho$ is replaced by one and (a) is the $q$-binomial theorem \eqref{eq:qbin}.
\end{proposition}
\begin{proof}
By Lemma~\ref{lem:conv}, the coefficients are bounded by $1/((q;q)_\infty(q^c;q)_\infty)$, which is at most $1/((q;q)_\infty(q^{y};q)_\infty)$ in case (a) and at most $1/((q;q)_\infty(q^{b};q)_\infty)$ in case (b), uniformly in the limiting variable. Dominated convergence therefore applies to the series. In case (a), (P2) gives $\tilde B_q(b+n,y;p)\to g(p)\kappa_0(y;p)$ for each $n$, and
\[
B_0(b,b+y)=\frac{\Gamma_q(b)\Gamma_q(y)}{\Gamma_q(b+y)}\longrightarrow\frac{(1-q)(q;q)_\infty}{(q^y;q)_\infty}
\]
by the definition of $\Gamma_q$; the limit then follows from \eqref{eq:qbin}. In case (b), the last statement of (P2) gives $\tilde B_q(b+n,c-b;p)\to g(p)\kappa_0(b+n;p)$, and $B_0(b,c)\to\kappa_0(b;0)$. Finally $\kappa_0(y;p)\le\kappa_0(y;0)$ by (P1) and $g<1$ give $\rho(y;p)<1$, since $\rho(y;p)=g(p)\kappa_0(y;p)/\kappa_0(y;0)$.
\end{proof}

The following relations hold for the coefficients themselves and follow from (P1)--(P3).
\begin{proposition}[Derivative and contiguous relations]\label{prop:contig}
\begin{equation}\label{eq:deriv}
D_{q,z}\,\Phi(a,b;c;z)=\frac{(1-q^a)(1-q^b)}{(1-q)(1-q^c)}\,\Phi(a+1,b+1;c+1;z),
\end{equation}
\begin{equation}\label{eq:contiga}
\Phi(a,b;c;z)-(1-q^a)\,\Phi(a+1,b;c;z)=q^a\,\Phi(a,b;c;qz),
\end{equation}
\begin{multline}\label{eq:contigbc}
\Phi(a,b;c;z)=\frac{[b]}{[c]}\,\Phi(a,b+1;c+1;z)+\frac{[c-b]}{[c]}\,\Phi(a,b;c+1;z)\\
-\frac{[b][c-b]}{[c][c+1]}\Bigl[\Phi(a,b+1;c+2;z)-q^{c+1}\,\Phi(a,b+1;c+2;qz)\Bigr].
\end{multline}
\end{proposition}
\begin{proof}
For \eqref{eq:deriv}, $D_{q,z}z^{n+1}=[n+1]z^n$ and $A_{n+1}[n+1]=\frac{1-q^a}{1-q}\,\frac{(q^{a+1};q)_n}{(q;q)_n}$; moreover $\tilde B_q(b+n+1,c-b;p)=\tilde B_q((b+1)+n,(c+1)-(b+1);p)$, and the first ratio in \eqref{eq:B0ratios} converts the normalisation. \\
For \eqref{eq:contiga}, $(1-q^a)A_n(a+1)=A_n(a)(1-q^{a+n})$, and the factor $q^n$ acts as the substitution $z\mapsto qz$ on the coefficient of $z^n$. \\
For \eqref{eq:contigbc}, apply (P3) with $x=b+n$ and $y=c-b$, multiply by $g(p)A_nz^n/B_0(b,c)$ and sum over $n$. The first three terms become the three functions on the right, with the normalisations given by the first three ratios in \eqref{eq:B0ratios}. In the last term the factor $1-q^{x+y+1}=1-q^{c+1}q^n$ produces $\Phi(z)-q^{c+1}\Phi(qz)$.
\end{proof}

\begin{lemma}[Gauge identity]\label{lem:gauge}
For positive $p$,
\begin{multline*}
D_{q,p}\tilde B_q(x,y;p)=-\bigl[(1+q)+(1-q)qp\bigr]\tilde B_q-h(p)\Bigl[q^{1-y}\bigl(\tilde B_q(x,y-1)-\tilde B_q\bigr)\\
+q^{1-x}\bigl(\tilde B_q(x-1,y)-\tilde B_q\bigr)+(1-q)qp\,\tilde B_q\Bigr].
\end{multline*}
\end{lemma}
\begin{proof}
Since $\tilde B_q=gB_q$ and $g(qp)=h(p)g(p)$,
\[
\tilde B_q(p)-\tilde B_q(qp)=g(p)\bigl[(1-h)B_q(p)+h\,(B_q(p)-B_q(qp))\bigr],
\]
and $1-h=-(1-q)p\,[(1+q)+(1-q)qp]$. Insert (P4) for $D_{q,p}B_q$ and multiply by $g(p)$, which does not depend on $x$ and $y$. Writing instead $\tilde B_q(p)-\tilde B_q(qp)=g(p)[B_q(p)-B_q(qp)]+g(p)(1-h)B_q(qp)$ gives the equivalent form of \cite{PaperA}.
\end{proof}

\begin{theorem}[$p$-difference relation]\label{thm:pdiff}
Let $b>1$ and $c-b>1$. For $\lvert z\rvert<q$ and positive $p$,
\begin{multline*}
D_{q,p}\Phi(a,b;c;z)=-\bigl[(1+q)+(1-q)qp\bigr]\Phi(a,b;c;z)\\
-h(p)\Bigl\{q^{1-c+b}\Bigl(\tfrac{[c-1]}{[c-b-1]}\,\Phi(a,b;c-1;z)-\Phi(a,b;c;z)\Bigr)\\
+q^{1-b}\Bigl(\tfrac{[c-1]}{[b-1]}\,\Phi(a,b-1;c-1;z/q)-\Phi(a,b;c;z/q)\Bigr)+(1-q)qp\,\Phi(a,b;c;z)\Bigr\}.
\end{multline*}
By Theorem~\ref{thm:merom} both sides are meromorphic in $z$, so the identity holds for all $z$ away from the poles.
\end{theorem}
\begin{proof}
Apply Lemma~\ref{lem:gauge} with $x=b+n$ and $y=c-b$, multiply by $A_nz^n/B_0(b,c)$ and sum. The terms with $y-1=(c-1)-b$ and with $x-1=(b-1)+n$ are converted by the last two ratios in \eqref{eq:B0ratios}. The factor $q^{1-x}=q^{1-b}q^{-n}$ replaces $z$ by $z/q$, which requires $\lvert z\rvert<q$ for absolute convergence. The identity of meromorphic functions then extends to the plane.
\end{proof}

\begin{theorem}[A $q$-difference equation in $z$]\label{thm:zeq}
Let $p$ be positive and let $\sigma f(z)=f(qz)$. There are polynomials $P_0,\dots,P_3$, with coefficients depending on $q,a,b,y,p$ and not all identically zero, such that
\[
\sum_{j=0}^3P_j(\sigma)\Bigl[z^{-j}\Bigl(\Phi(z)-\sum_{i<j}\tau_iz^i\Bigr)\Bigr]=0,
\]
where $\tau_i$ is the coefficient of $z^i$ in \eqref{eq:Phi}. Consequently $\Phi$ satisfies a nontrivial linear homogeneous $q$-difference equation in $z$ with polynomial coefficients.
\end{theorem}
\begin{proof}
Put $\beta_n=g(p)B_q(b+n,y;p)/B_0(b,c)$, so that $\tau_n=A_n\beta_n$. By (P5) with $x=b+n$,
\[
\sum_{j=0}^3C_j(q^{b+n})\,\beta_{n+j}=0\qquad(n\ge0).
\]
We substitute $\beta_{n+j}=\tau_{n+j}/A_{n+j}$, use $A_{n+1}=A_n(1-q^{a+n})/(1-q^{n+1})$, and multiply by $A_{n+3}\prod_{i=0}^{2}(1-q^{n+1+i})$. This gives
\[
\sum_{j=0}^3P_j(q^n)\,\tau_{n+j}=0\qquad(n\ge0),
\]
with polynomials $P_j$ in $q^n$. On the coefficient of $z^n$ of a power series, $\sigma$ acts as multiplication by $q^n$, and
\[
\sum_{n\ge0}\tau_{n+j}\,z^n=z^{-j}\Bigl(\Phi(z)-\sum_{i<j}\tau_iz^i\Bigr).
\]
This gives the identity for small $\lvert z\rvert$, and by Theorem~\ref{thm:merom} for all $z$ away from the poles. The terms $z^{-j}\sum_{i<j}\tau_iz^i$ are combinations of $z^{-1}$, $z^{-2}$ and $z^{-3}$, so applying the operator $\prod_{m=1}^3(\sigma-q^{-m})$ to the identity yields a homogeneous equation for $\Phi$. The resulting operator $\prod_{m=1}^3(\sigma-q^{-m})\circ\sum_jP_j(\sigma)z^{-j}$ is nonzero, because some $P_j$ is a nonzero polynomial and the ring of $q$-difference operators with Laurent polynomial coefficients has no zero divisors.
\end{proof}

For $p=0$ the ratio $\beta_{n+1}/\beta_n$ is a rational function of $q^n$, so the same argument with a first-order recurrence gives Heine's second-order $q$-difference equation \cite{GR}; this is a consistency check. For positive $p$ the order and the coefficients of the equation in Theorem~\ref{thm:zeq} are not minimal in general (see the open problems).

\begin{theorem}[Euler-type integral]\label{thm:euler}
Let $a>0$, $b>0$, $c>b$, $p\ge0$ and $y=c-b$. For $\lvert z\rvert<1$,
\[
\Phi(z)=\frac{\cq\,g(p)}{B_0(b,c)}\int_0^\infty w_{b,y}(t)\,K_p(t)\,F_z(t)\,\frac{dt}t,
\]
where
\[
F_z(t)={}_2\phi_1\!\Bigl(q^a,0;-\frac{q^{b+1}}t;q,z\Bigr).
\]
\end{theorem}
\begin{proof}
By \eqref{eq:wshift2}, $w_{b+n,y}=w_{b,y}/(-q^{b+1}/t;q)_n$. Insert this in \eqref{eq:Bq} for $B_q(b+n,y;p)$, multiply by $A_nz^n$ and sum over $n$. The interchange of sum and integral is justified by dominated convergence, because
\[
0<\frac1{(-q^{b+1}/t;q)_n}\le1\qquad\text{and}\qquad\sum_nA_n\lvert z\rvert^n<\infty .
\]
\end{proof}

We now turn to terminating series.

\begin{definition}[Terminating extended Heine function]\label{def:term}
Let $N$ be a positive integer, $b>0$, $c>b$, $p\ge0$ and $y=c-b$. Replacing $q^a$ by $q^{-N}$ in \eqref{eq:Phi} gives
\[
\Phi(-N,b;c;z)=\sum_{n=0}^N\frac{(q^{-N};q)_n}{(q;q)_n}\,\frac{\tilde B_q(b+n,y;p)}{B_0(b,c)}\,z^n ,
\]
a polynomial of degree $N$ in $z$; no condition on $z$ is needed. The parameter $a$ is then not positive, so Definition~\ref{def:Phi} does not apply, but the results above whose proofs use only the coefficients, namely Proposition~\ref{prop:contig}, Lemma~\ref{lem:gauge}, Theorem~\ref{thm:pdiff} (with $\Phi(a,\cdot)$ read as the terminating function) and the arguments based on (P2) and \eqref{eq:qbinfin}, remain valid.
\end{definition}

\begin{proposition}[Finite $q$-binomial formula]\label{prop:finite}
Let $p$ be positive. For every complex $z$,
\begin{equation}\label{eq:finite}
\Phi(-N,b;c;z)=\frac{g(p)}{B_0(b,c)}\sum_{k\ge0}\kappa_k\,q^{kb}\,(q^{k-N}z;q)_N ,
\end{equation}
and the series converges absolutely.
\end{proposition}
\begin{proof}
Insert (P2) into the definition and sum over $n$ with the terminating form \eqref{eq:qbinfin} with $u=q^kz$. Since
\[
\lvert(q^{k-N}z;q)_N\rvert\le(-\lvert z\rvert q^{-N};q)_N\qquad\text{for all }k\ge0,
\]
and $\sum_k\kappa_kq^{kb}<\infty$, the series converges absolutely, and the interchange of the finite sum and the series is justified.
\end{proof}

\begin{theorem}[Summation of Chu--Vandermonde type]\label{thm:vdm}
Let $b>0$, $c>b$ and $p\ge0$. For every positive integer $N$,
\[
\Phi(-N,b;c;q)=q^{N(b+1)+N(N-1)/2}\,\frac{g(p)\,M_{-N}(b+N,c-b;p)}{B_0(b,c)} .
\]
For $p=0$ the right side equals 
$q^{bN}\,\frac{(q^{c-b};q)_N}{(q^c;q)_N}$, which is the value given by the $q$-Chu--Vandermonde sum.
\end{theorem}
\begin{proof}
By the argument of Theorem~\ref{thm:euler} (a finite sum here) it suffices to evaluate the inner terminating series at $z=q$. The $q$-Chu--Vandermonde sum \cite[(II.6)]{GR} reads
\[
{}_2\phi_1(q^{-N},\beta;\gamma;q,q)=\frac{(\gamma/\beta;q)_N\,\beta^N}{(\gamma;q)_N},
\]
and letting $\beta$ tend to zero gives
\[
{}_2\phi_1(q^{-N},0;\gamma;q,q)=\frac{(-\gamma)^N\,q^{N(N-1)/2}}{(\gamma;q)_N}.
\]
With $\gamma=-q^{b+1}/t$ we have $(-\gamma)^N=(q^{b+1}/t)^N$, and $w_{b,y}/(\gamma;q)_N=w_{b+N,y}$ by \eqref{eq:wshift2}. Hence the integrand becomes $q^{N(b+1)+N(N-1)/2}\,w_{b+N,y}\,K_p\,t^{-N}$, which is the claim. For $p=0$ we use (P7) with $x=b+N$, $y=c-b$ and $k=-N$; the condition $-x<k<y$ holds since $-b-N<-N<c-b$. It gives
\[
M_{-N}(b+N,c-b;0)=B_q(b+N,c-b;0)\,q^{-N(N+1)/2}\,\frac{(q^{c-b};q)_N}{(q^b;q)_N}.
\]
By (P1) and $\Gamma_q(s+N)/\Gamma_q(s)=(1-q)^{-N}(q^s;q)_N$, one has $B_q(b+N,c-b;0)/B_0(b,c)=(q^b;q)_N/(q^c;q)_N$. Since $g(0)=1$, the right side of the theorem equals
\[
q^{N(b+1)+N(N-1)/2-N(N+1)/2}\,\frac{(q^{c-b};q)_N}{(q^c;q)_N}=q^{bN}\,\frac{(q^{c-b};q)_N}{(q^c;q)_N},
\]
which is the $q$-Chu--Vandermonde value.
\end{proof}
\begin{corollary}[A finite identity for $B_q$]\label{cor:finite}
For $b>0$, $y>0$, $p\ge0$ and every positive integer $N$,
\begin{equation}\label{eq:finiteid}
\sum_{n=0}^N\frac{(q^{-N};q)_n}{(q;q)_n}\,q^n\,B_q(b+n,y;p)=q^{N(b+1)+N(N-1)/2}\,M_{-N}(b+N,y;p).
\end{equation}
\end{corollary}
\begin{proof}
Multiply the formula of Theorem~\ref{thm:vdm} by $B_0(b,c)/g(p)$ and use Definition~\ref{def:term} at $z=q$.
\end{proof}

We note some special cases. For $p=0$ the function is Heine's series \cite{Heine,Heine2,GR}. As $q$ tends to one, $(q^a;q)_n/(q;q)_n\to(a)_n/n!$ and, by (P6), $\tilde B_q(b+n,c-b;p)/B_0(b,c)\to B(b+n,c-b;p)/B(b,c-b)$, so that the coefficients tend termwise to those of the extended Gauss function of \cite{CQSP,CQRZ}; we do not prove that the sum converges to it. At $p=0$, Proposition~\ref{prop:qbin}, Theorem~\ref{thm:vdm} and Proposition~\ref{prop:finite} reduce to the $q$-binomial theorem, the series ${}_2\phi_1(q^a,q^b;0;q,z)$, the $q$-Chu--Vandermonde sum and the terminating $q$-binomial formula \cite[Sections~1.2, 1.3, (II.6)]{GR}. As $a$ tends to zero, $\Phi$ tends to the constant $\tilde B_q(b,y;p)/B_0(b,c)$, which equals one only for $p=0$.

Finally we examine the transformations of Heine's series \cite[Section~1.4]{GR}. We begin with the one that extends.

\begin{theorem}[Extended Heine transformation]\label{thm:heine1}
Let $p$ be positive, $a>0$, $b>0$, $c>b$ and $y=c-b$. Then, as an identity of meromorphic functions on $\mathbb C$ (that is, for $z\notin\{q^{-m}:m\ge0\}$),
\begin{equation}\label{eq:heine1}
\Phi(a,b;c;z)=\frac{g(p)}{B_0(b,c)}\,\frac1{(z;q)_\infty}\sum_{k\ge0}\kappa_k\,q^{kb}\,(z;q)_k\,(q^{a+k}z;q)_\infty ,
\end{equation}
where $\kappa_k=\kappa_k(y;p)$ and the series converges absolutely and locally uniformly in $z$, so that its sum is an entire function. Consequently, if $q^az\ne q^{-j}$ for $j\ge0$,
\[
\Phi(a,b;c;z)=\frac{(q^az;q)_\infty}{(z;q)_\infty}\cdot\frac{g(p)}{B_0(b,c)}\sum_{k\ge0}\kappa_k\,q^{kb}\,\frac{(z;q)_k}{(q^az;q)_k}.
\]
\end{theorem}
\begin{proof}
For $\lvert z\rvert<1$ we have $(q^{a+k}z;q)_\infty/(q^kz;q)_\infty=(q^{a+k}z;q)_\infty\,(z;q)_k/(z;q)_\infty$, so \eqref{eq:heine1} is \eqref{eq:heinexp}. Since $\lvert1-x\rvert\le1+\lvert x\rvert$ and $q^{a+k}\le1$, we get $\lvert(z;q)_k\rvert\le(-\lvert z\rvert;q)_\infty$ and $\lvert(q^{a+k}z;q)_\infty\rvert\le(-\lvert z\rvert;q)_\infty$. Together with $\sum_k\kappa_kq^{kb}=B_q(b,y;p)<\infty$ this gives absolute and locally uniform convergence of the series for all $z$. Both sides of \eqref{eq:heine1} are meromorphic on the plane, so the identity theorem extends it from the unit disc. The second form follows from $(q^{a+k}z;q)_\infty=(q^az;q)_\infty/(q^az;q)_k$.
\end{proof}

For $p=0$ the same computation, with $\kappa_k(y;0)=(1-q)(q;q)_\infty(q^y;q)_k/((q^y;q)_\infty(q;q)_k)$ and $g(0)=1$, gives
\[
{}_2\phi_1(q^a,q^b;q^c;q,z)=\frac{(q^b,q^az;q)_\infty}{(q^c,z;q)_\infty}\;{}_2\phi_1(q^{c-b},z;q^az;q,q^b),
\]
which is Heine's first transformation \cite[Section~1.4]{GR}. For positive $p$ the coefficients $(q^{c-b};q)_k/(q;q)_k$ are replaced by the positive numbers $\kappa_k(y;p)$, and the prefactor by $g(p)/B_0(b,c)$.

Formula \eqref{eq:heine1} has three consequences.

\begin{corollary}\label{cor:heine1}
Let $p>0$ and the parameters be as in Theorem~\ref{thm:heine1}.
\begin{enumerate}
\item[(a)] The extended confluent Heine function satisfies 
\[
\Psi(b;c;z)=\dfrac{g(p)}{B_0(b,c)\,(z;q)_\infty}\displaystyle\sum_{k\ge0}\kappa_k\,q^{kb}\,(z;q)_k.
\]
\item[(b)] If $b>0$, then $\Phi(a,b;c;z;p)$ tends, as $p\to0^+$, to the meromorphic continuation of Heine's series ${}_2\phi_1(q^a,q^b;q^c;q,z)$, locally uniformly on compact subsets of $\mathbb C\setminus\{q^{-m}:m\ge0\}$.
\item[(c)] Replacing $q^a$ by $q^{-N}$ in \eqref{eq:heine1} gives back the finite formula \eqref{eq:finite}.
\end{enumerate}
\end{corollary}
\begin{proof}
(a) Let $q^a\to0$ in \eqref{eq:heine1}; then $(q^{a+k}z;q)_\infty\to1$ and the bound in the proof of Theorem~\ref{thm:heine1} gives domination. \\
(b) First, $\kappa_k(y;0)$ in (P2) equals the integral formula of (P2) taken at $p=0$. Indeed, let $x\to\infty$ in (P7) at the integer $-k$, which is allowed for $x>k$; since $w_{x,y}$ decreases to $w_{\infty,y}$, monotone convergence gives $\cq\int_0^\infty w_{\infty,y}(t)\,t^{-k}\,dt/t=\kappa_0(y;0)\,q^{-k(k+1)/2}(q^y;q)_k$, and multiplying by $q^{k(k+1)/2}/(q;q)_k$ gives $\kappa_0(y;0)(q^y;q)_k/(q;q)_k=\kappa_k(y;0)$. Next, the kernel $K_p(t)=e_q(-pt)\,e_q(-pq/t)$ is decreasing in $p$ and tends to $1$ as $p\to0^+$, so by monotone convergence the numbers $\kappa_k(y;p)$ increase to $\kappa_k(y;0)$, and $g(p)\to1$. Moreover $\kappa_k(y;p)q^{kb}\le\kappa_k(y;0)q^{kb}$, which is summable for $b>0$, and the factors $(z;q)_k(q^{a+k}z;q)_\infty$ are bounded locally uniformly by $(-\lvert z\rvert;q)_\infty^2$. Hence, uniformly in $p$ and locally uniformly in $z$, the tail $\sum_{k\ge K}$ of the right side of \eqref{eq:heine1} is at most $(-\lvert z\rvert;q)_\infty^2\sum_{k\ge K}\kappa_k(y;0)q^{kb}$, which tends to zero as $K\to\infty$, while each of the finitely many remaining terms converges uniformly on compact subsets of $\mathbb C\setminus\{q^{-m}:m\ge0\}$. This gives locally uniform convergence of the right side of \eqref{eq:heine1} to its value at $p=0$, which is Heine's series by the transformation displayed above. \\
(c) Since $(q^{k-N}z;q)_N=(q^{-N}z;q)_N\,(z;q)_k/(q^{-N}z;q)_k$, the second form of Theorem~\ref{thm:heine1} becomes \eqref{eq:finite}.
\end{proof}

In particular, part (b) shows that for positive $p$ the continuation of Theorem~\ref{thm:merom} deforms Heine's own meromorphic continuation continuously in the extension parameter. In contrast with the extended Heine transformation, Euler's transformation does not extend in general.

\begin{proposition}[Euler's transformation does not extend in general]\label{prop:euler}
Let $p$ be positive, $0<b<c$ and $y=c-b$, and consider the identity
\begin{equation}\label{eq:eulerid}
\Phi(a,b;c;z)=\frac{(q^{a+b-c}z;q)_\infty}{(z;q)_\infty}\,\Phi(c-a,c-b;c;q^{a+b-c}z).
\end{equation}
\begin{enumerate}
\item[(i)] If \eqref{eq:eulerid} holds for two different values of $a$ in $(0,c)$, then
\begin{equation}\label{eq:condE}
(1-q^c)\,B_q(b,y+1;p)=(1-q^y)\,B_q(b,y;p).
\end{equation}
\item[(ii)] If \eqref{eq:eulerid} holds for all $a$ in $(0,c)$, then in addition
\begin{equation}\label{eq:condF}
\kappa_0(b;p)\,(q^c;q)_\infty=B_q(b,y;p)\,(q^y;q)_\infty .
\end{equation}
\end{enumerate}
\end{proposition}
\begin{proof}
Put
\[
r_0=\frac{\tilde B_q(b,y;p)}{B_0(b,c)},\qquad r_1=\frac{\tilde B_q(b+1,y;p)}{B_0(b,c)},\qquad r_2=\frac{\tilde B_q(b,y+1;p)}{B_0(b,c)},
\]
and $s=a+b-c$, $u=q^a$. By the symmetry (P1) and $B_0(c-b,c)=B_0(b,c)$, the constant term of $\Phi(c-a,c-b;c;w)$ is $r_0$, the same as that of $\Phi(a,b;c;z)$, and its first coefficient is
\[
\frac{1-q^{c-a}}{1-q}\,\frac{\tilde B_q(c-b+1,b;p)}{B_0(c-b,c)}=\frac{1-q^{c-a}}{1-q}\,r_2 .
\]
The coefficient of $z$ on the left of \eqref{eq:eulerid} is $(1-u)r_1/(1-q)$. On the right, $(q^sz;q)_\infty/(z;q)_\infty=1+\frac{1-q^s}{1-q}z+\cdots$, so the coefficient of $z$ is $\bigl[r_0(1-q^s)+q^s(1-q^{c-a})\,r_2\bigr]/(1-q)$. With $q^s=uq^{b-c}$ and $q^{c-a}=q^c/u$, equating the two gives
\[
r_1-r_0+q^br_2=u\bigl[r_1-q^{b-c}(r_0-r_2)\bigr].
\]
(i) If this holds for two distinct values of $u$, both sides vanish, so that $r_1=r_0-q^br_2$ and $r_1=q^{b-c}(r_0-r_2)$. Eliminating $r_1$ gives $r_2=r_0(1-q^{c-b})/(1-q^c)$, which is \eqref{eq:condE} after multiplying by $B_0(b,c)/g(p)$.\\
(ii) All coefficients on both sides of \eqref{eq:eulerid} are continuous in $a$ on $(0,c)$. Letting $a\to0$ the left side tends to the constant $r_0$, since $(q^a;q)_n\to0$ for $n\ge1$, and with $w=q^{b-c}z$ the identity becomes
\[
\Phi(c,c-b;c;w)=r_0\,\frac{(q^{c-b}w;q)_\infty}{(w;q)_\infty}=r_0\sum_{n\ge0}\frac{(q^{y};q)_n}{(q;q)_n}\,w^n
\]
near $w=0$. The coefficient of $w^n$ on the right tends to $r_0(q^y;q)_\infty/(q;q)_\infty$. By Proposition~\ref{prop:pole}, applied to $\Phi(c,c-b;c;w)$, whose parameters are $a'=c$, $b'=c-b$ and $y'=b$, the coefficient on the left tends to $(q^c;q)_\infty\,g(p)\,\kappa_0(b;p)/\bigl((q;q)_\infty B_0(b,c)\bigr)$. Equating the two limits and using $r_0=g(p)B_q(b,y;p)/B_0(b,c)$ gives \eqref{eq:condF}.
\end{proof}

The extension parameter therefore preserves Heine's first transformation, where the weights $\kappa_k$ replace the Heine coefficients and only the expansion (P2) is used, but it does not preserve Euler's transformation in general, which requires the product structure of the coefficients. Classically, the Pfaff-type transformation of the extended Gauss function holds for positive extension parameter; it follows from the integral representation by the substitution $t\mapsto1-t$, which leaves the kernel unchanged \cite{CQSP,AAR}, while the classical Euler transformation fails in the same way as above. The $q$-analogue of the substitution is $t\mapsto q/t$; it gives only the symmetry (P1), and no analogue of the variable $z/(z-1)$ is available, so a transformation of the classical Pfaff shape remains open. We have not found an extension of Heine's second transformation. The nonterminating $q$-Gauss sum also does not extend in the natural form with the right side $\tilde B_q(b,c-a-b;p)/B_0(b,c)$ at the point $z=q^{c-a-b}$.

%.......................................................................................................Section 4

\section{The extended confluent Heine function}
In the classical theory the extended confluent hypergeometric function is obtained from the extended Gauss function by letting one numerator parameter tend to infinity \cite{CQSP}. In the same way we let $q^a$ tend to zero in Definition~\ref{def:Phi}; the factor $(q^a;q)_n$ then tends to one.
\begin{definition}[Extended confluent Heine function]\label{def:Psi}
Let $b>0$, $c>b$, $p\ge0$ and $y=c-b$. Put
\begin{equation}\label{eq:Psi}
{}_1\Phi_1(q^b;q^c;q,z;p)=\sum_{n=0}^\infty\frac1{(q;q)_n}\,\frac{\tilde B_q(b+n,y;p)}{B_0(b,c)}\,z^n .
\end{equation}
\end{definition}
We write $\Psi(b;c;z)$ for this function. For $p=0$ it is the series
\[
{}_2\phi_1(0,q^b;q^c;q,z)=\sum_{n\ge0}\frac{(q^b;q)_n}{(q;q)_n\,(q^c;q)_n}\,z^n,
\]
a standard $q$-analogue of Kummer's function \cite{GR}.

\begin{theorem}\label{thm:conf}
Let $b>0$ and $c>b$.
\begin{enumerate}
\item[(a)] For $\lvert z\rvert<1$ the series \eqref{eq:Psi} converges absolutely, since its coefficients are bounded by the constant $M$ of Lemma~\ref{lem:conv}, and $\Psi(b;c;z)=\lim_{a\to\infty}\Phi(a,b;c;z)$.
\item[(b)] For positive $p$ and $\lvert z\rvert<1$,
\[
\Psi(b;c;z)=\frac{g(p)}{B_0(b,c)}\sum_{k\ge0}\frac{\kappa_k\,q^{kb}}{(q^kz;q)_\infty}.
\]
This is meromorphic on the plane with simple poles among the points $q^{-m}$, and its residue at $q^{-m}$ is given by \eqref{eq:residues} with the factor $(q^{a+k-m};q)_\infty$ replaced by one.
\item[(c)] $D_{q,z}\Psi(b;c;z)=\dfrac{1-q^b}{(1-q)(1-q^c)}\,\Psi(b+1;c+1;z)$.
\end{enumerate}
The contiguous relation of Proposition~\ref{prop:contig}, the $p$-difference relation of Theorem~\ref{thm:pdiff}, the integral representation of Theorem~\ref{thm:euler} and the limit of Proposition~\ref{prop:qbin}(a) hold for $\Psi$ with $(q^a;q)_n$ replaced by one, with inner function $\sum_nz^n/((q;q)_n(\gamma;q)_n)$, $\gamma=-q^{b+1}/t$, in the integral, and with limit $\rho(y;p)/(z;q)_\infty$.
\end{theorem}
\begin{proof}
(a) For fixed $n$, $(q^a;q)_n$ tends to one as $a\to\infty$, and the bound $M$ gives domination by $M\lvert z\rvert^n$, so dominated convergence for series gives the limit. \\
(b) In the proof of Theorem~\ref{thm:merom}, replace \eqref{eq:qbin} by $\sum_nu^n/(q;q)_n=1/(u;q)_\infty$; the estimates and the residue computation are unchanged. \\
(c) This is the coefficient identity $[n+1]/(q;q)_{n+1}=1/((1-q)(q;q)_n)$ combined with the first ratio in \eqref{eq:B0ratios}. The remaining statements use only the coefficient $\tilde B_q$ and the structure of the sum over $n$, not the form of $A_n$, together with $\sum_nz^n/(q;q)_n=1/(z;q)_\infty$.
\end{proof}

%.......................................................................................................Section 5

\section{Conclusion and open problems}
We have defined extended Heine and confluent Heine functions for a nonnegative extension parameter and proved the properties listed in the abstract; for $p=0$ they are Heine's series. The main structural results are the meromorphic continuation with explicit residues (Theorem~\ref{thm:merom}) and the extension of Heine's first transformation (Theorem~\ref{thm:heine1}), which also shows that the function tends to Heine's as the extension parameter tends to zero. For positive $p$ the constant term is less than one, and the Chu--Vandermonde-type sum involves a moment and not a value of $q$-extended beta function.

We close with three questions that we have not been able to settle. First, does a transformation of Pfaff shape, with the variable $z/(z-1)$, or Heine's second transformation, have an analogue for positive extension parameter, given that Heine's first transformation extends and Euler's does not? Second, what is the minimal order of the $q$-difference equation in the argument, and what are its coefficients? Third, can the limit as $q$ tends to one be justified for the function itself, and not only termwise, so that the classical extended Gauss function is recovered?

\end{document}